\documentclass[12pt]{amsart}
\usepackage[letterpaper, margin=1in]{geometry}
\usepackage{graphicx}
\usepackage{amsmath,amssymb,amsthm,mathtools}
\usepackage[all]{xy}
\usepackage[utf8]{inputenc}
\usepackage[hidelinks]{hyperref}
\usepackage{enumitem}
\usepackage{xcolor}
\usepackage{tikz-cd}
\usepackage{tikz}
\usepackage{import}

\title{Period and index of the generic polarized K3 surfaces}

\newtheorem{theorem}{Theorem}

\newtheorem{lemma}{Lemma}
\newtheorem{proposition}{Proposition}

\definecolor{yellow}{rgb}{0.99,0.99,0.80}
\begin{document}

\author{Qixiao MA}
\address{Institute of Mathematical Sciences, ShanghaiTech University, 201210, Shanghai, China}
\email{maqx1@shanghaitech.edu.cn}

\begin{abstract}
Let $g\geq3$ be an integer, and let $(S_g,h)$ be the generic primitively polarized K3 surface of degree $2g-2$. We prove that the Brauer obstruction class to representing $h$ by a line bundle has period $\mathrm{gcd}(g+1,12)$
and that the index of $S_g$ is $2\cdot\mathrm{gcd}(g^2-1,12)$.
\end{abstract}

\maketitle
\section{Introduction}
Throughout we work over the field $\mathbb{C}$ of complex numbers.
\subsection{The moduli stack $\mathcal{F}_g$}Let $g\geq2$ be an integer. Let $\mathcal{F}_g$ be the moduli stack of primitively polarized K3 surfaces of degree $2g-2$. It is an irreducible smooth Deligne-Mumford stack of dimension $19$, and generically automorphism free for $g\geq3$ -- we refer to \cite{zbMATH06617332} for details. Given a test scheme $T$, an object of $\mathcal{F}_g(T)$ is a pair $$(q\colon X\to T,s\in\mathrm{Pic}_{X/T}(T))$$ where $q\colon X\to T $ is a family of proper smooth K3 surfaces and $h\in\mathrm{Pic}_{X/T}(T)$ is a section of the relative Picard functor, such that for every geometric point $\overline{t}\to T$, the class $h_{\overline{t}}$ is (1) ample and (2) primitive and (3) satisfies $h_{\bar t}^2=2g-2$.

\subsection{Brauer class of the polarization}In general, the class $h$ is not necessarily represented by line bundles on $X$, the obstruction is given by the following exact sequence
$$\xymatrix{0\ar[r]&\mathrm{Pic}(T)\ar[r]^{q^*}&\mathrm{Pic}(X)\ar[r]^-{\epsilon}&\mathrm{Pic}_{X/T}(T)\ar[r]^-{\mathrm{d}_2^{0,1}}&\mathrm{Br}(T),}$$
where $\epsilon$ is the edge map and $\mathrm{d}_{2}^{0,1}$ is the transgression map in the Leray spectral sequence for the \'etale sheaf $\mathbb{G}_{m,X}$ along $q\colon X\to T$. The period of the class $\mathrm{d}_2^{0,1}(h)\in\mathrm{Br}(T)$ is the least positive integer $m$ such that $mh$ is represented by a line bundle on $X$. 

\subsection{Main Results} Throughout we will assume $g\geq3$, so that the moduli stack $\mathcal{F}_g$ is generically automorphism free, and that the generic fiber over $\mathcal{F}_g$ is a variety. Here are the main results:
\begin{theorem}\label{thm1}
Let 
$(\pi\colon\mathcal{S}_g\to\mathcal{F}_g,h_{\mathrm{taut}}\in\mathrm{Pic}_{\mathcal{S}_g/\mathcal{F}_g}(\mathcal{F}_g))$ be the tautological family of primitively polarized K3 surfaces of degree $2g-2$, then
the Brauer class of $\mathrm{d}_2^{0,1}(h_{\mathrm{taut}})$ has period $$\mathrm{gcd}(g+1,12).$$
\end{theorem}
Since the natural restriction $\mathrm{Br}(\mathcal{F}_g)\to\mathrm{Br}(\mathbb{C}(\mathcal{F}_g))$ is injective by \cite[Proposition 2.5(iv)]{zbMATH07275229}, the period for $\mathrm{d}_2^{0,1}(h_{\mathrm{taut}})|_{\mathbb{C}(\mathcal{F}_g)}=\mathrm{d}_2^{0,1}(h_{\mathrm{taut}}|_{\mathbb{C}(\mathcal{F}_g)})$ is also $\mathrm{gcd}(g+1,12)$.
\begin{theorem}\label{thm2}
Let $S_g/\mathbb{C}(\mathcal{F}_g)$ be the generic fiber of the tautological family, then the degree map $\mathrm{deg}\colon \mathrm{CH}_0(S_g)\to\mathbb{Z}$ has image $$2\cdot\mathrm{gcd}(g^2-1,12)\cdot \mathbb{Z}.$$
\end{theorem}

We obtain the lower bounds by constructing polarized K3 surfaces that detect the required prime-power divisors. The constructions are similar to those done in  \cite{zbMATH06249196}.

\subsection{Relation with O'Grady's Franchetta conjecture}Let $g\geq3$ be an integer. Let $\mathcal{F}^\circ_g\subseteq\mathcal{F}_g$ be the dense open subscheme parameterizing 
polarized K3 surfaces with trivial automorphisms, and let $\pi\colon \mathcal{S}_g^\circ\to\mathcal{F}_g^\circ$ be the universal family. 

In \cite[Question 5.3]{zbMATH06448861}, O'Grady asked whether for all points $[X]\in\mathcal{F}_g^\circ(\mathbb{C})$, the image of the natural restriction 
$$\rho\colon \mathrm{CH}^2(\mathcal{S}_g^\circ)\to \mathrm{CH}_0(X)$$
consists of multiples of the Beauville-Voisin class $\mathfrak{o}_X$ -- the unique class in $\mathrm{CH}_0(X)$ with $24\cdot\mathfrak{o}_X=c_2(T_X)$. The assertion that
$$\mathrm{Im}(\rho)\subseteq\mathbb{Z}\cdot\mathfrak{o}_X,\ \ \textrm{for every\ } [X]\in\mathcal{F}_g^\circ(\mathbb{C})$$ is known as O'Grady's  generalized Franchetta conjecture for polarized K3 surfaces. 

\begin{proposition}If the generalized Franchetta conjecture holds for $g$, then $$\mathrm{Im}(\rho)=2\cdot\mathrm{gcd}(g^2-1,12)\cdot \langle\mathfrak{o}_X\rangle.$$
\end{proposition}
\begin{proof}
Since $\mathcal{F}^\circ_g$ is smooth, we can take a chain of specializations $\mathrm{Spec}(\mathbb{C}(\mathcal{F}_g))=x_0\rightsquigarrow x_1\cdots\rightsquigarrow x_{19}=[X]$ of points in $\mathcal{F}_g^\circ$, such that each step $x_{i-1}\rightsquigarrow x_i$ is given by a   
discrete valuation. Then $\rho$ factors into the restriction $j\colon \mathrm{CH}^2(\mathcal{S}_g)\to \mathrm{CH}_0(S_g)$ followed by
iterated specializations $s_i\colon \mathrm{CH}_0(\pi^{-1}(x_i))\to\mathrm{CH}_0(\pi^{-1}(x_{i+1}))$. Now $j$ is surjective and $s_i$ preserves the degrees, therefore $\mathrm{deg}(\mathrm{Im}(\rho))=\mathrm{deg}(\mathrm{CH}_0(S_g))=\mathrm{ind}(S_g)\cdot\mathbb{Z}$. The generalized Franchetta conjecture asserts that the degree map is injective on  $\mathrm{Im}(\rho)$, we conclude from Theorem~\ref{thm2}.\end{proof}
Currently, O'Grady's generalized Franchetta conjecture for polarized K3 surfaces has been verified for $g\leq 10$ and $g=12,13,16,18,20$ in \cite{zbMATH07004433}, $g=14$ in \cite{zbMATH07690544},  $g=11$ in \cite{arXiv:2511.16875},  $g=22$ in \cite{arXiv:2609.36909} and
$g=21$ in \cite{arXiv:2611.20018}.

In all the known cases, the universal family $\mathcal{S}^\circ_g$ is proved to be unirational \cite[Remark 1.4]{arXiv:2609.36909}, \cite[Corollary 5.9]{arXiv:2611.20018}, hence rationally connected. The cases are unknown when $\mathcal{F}_g$ is of general type, e.g. $g=47,51,55,59,61$ and $g\geq63$ \cite{zbMATH05199718}.

When $\mathcal{S}_g^\circ$ is  rationally connected, using \cite[Theorem 1.2.1]{zbMATH07078882}, Lu provides 
 a uniform proof to the generalized Franchetta's conjecture \cite[Theorem 1.2] {arXiv:2609.36909}.

\section{Proof of Theorem \ref{thm1}}
\subsection{The upper bound}
Let $\phi\colon U\to \mathcal{F}_g$ be an \'etale covering over which the class
$\alpha=\mathrm{d}_2^{0,1}(h_{\mathrm{taut}})$ is trivialized, then
$h_{\textrm{taut}}$ is represented by a line bundle $L$ on $\mathcal{S}_g\times_{\mathcal{F}_g,\phi} U$. Let $\pi_U\colon \mathcal{S}_g\times_{\mathcal{F}_g,\phi}U\to U$ be the base change of $\pi$, then the projectivization $\mathbb{P}(\pi_{U,*}L)$ descends to a Severi-Brauer scheme on $\mathcal{F}_g$ that represents the Brauer class $\alpha$, and the period of $\alpha$ divides the rank of $\pi_{U,*}L$.
\begin{enumerate}
\item By Kodaira vanishing and the Riemann-Roch formula, we have $\mathrm{rank}(\pi_{U,*}L)=2+(g-1)=g+1$, therefore $(g+1)\cdot\alpha=0$.
\item Now we repeat the same argument for $2h_{\textrm{taut}}$, the period of $2\alpha$ divides $\mathrm{rank}(\pi_{U,*}L^{\otimes2})$. By Riemann-Roch formula we have $\mathrm{rank}(\pi_{U,*}L^{\otimes 2})=2+4(g-1)=4g-2$, therefore $(4g-2)\cdot (2\alpha)=0$, equivalently $(8g-4)\cdot \alpha=0$.
\item Summing up the previous inequalities we have $\textrm{gcd}(g+1,8g-4)\cdot \alpha=0$. Now note that $8(g+1)-(8g-4)=12$, we have $\mathrm{gcd}(g+1,8g-4)=\mathrm{gcd}(g+1,12)$, hence $$\mathrm{per}(\alpha)\ |\ \mathrm{gcd}(g+1,12).$$
\end{enumerate}
\subsection{The lower bound}
Since the period of the Brauer class drops under specialization, it suffices to exhibit specific primitively polarized K3 surfaces that bounds the period from below.
More precisely, \begin{proposition}
If there exists a primitively polarized K3 surface $(X,h)$ of degree $2g-2$ defined over a field extension $K$ over $\mathbb{C}$, then $\mathrm{per}(\mathrm{d}_2^{0,1}(h))$ divides $\mathrm{per}(\mathrm{d}_{2}^{0,1}(h_{\mathrm{taut}}))$. 
\end{proposition}
\begin{proof}
Let us write $(X,h)=\phi^*(\pi\colon\mathcal{S}_g\to\mathcal{F}_g,h_{\mathrm{taut}})$, where $\phi\colon \mathrm{Spec}(K)\to\mathcal{F}_g$ is the classifying morphism. By naturality of the Leray spectral sequence, we have $\mathrm{d}_2^{0,1}(h)=\mathrm{d}_2^{0,1}(\phi^*h_{\textrm{taut}})=\phi^*\mathrm{d}_2^{0,1}(h_{\textrm{taut}})$, from which we conclude that if $r\cdot \mathrm{d}_2^{0,1}(h_{\mathrm{taut}})=0$, then $r\cdot\mathrm{d}_2^{0,1}(h)=0$.
\end{proof}
Now we have
$$\mathrm{per}(\mathrm{d}_2^{0,1}(h))\ |\ \mathrm{per}(\mathrm{d}_2^{0,1}(h_{\mathrm{taut}}))\ |\ \mathrm{gcd}(g+1,12)$$
since we can give lower bounds for $\mathrm{per}(\mathrm{d}_2^{0,1}(h_{\textrm{taut}}))$ via different specializations, it suffices to find $(X,h)$ that has the same primary part with $\mathrm{gcd}(g+1,12)$:
\begin{enumerate}
\item $\mathrm{per}(\mathrm{d}_2^{0,1}(h))=3$ when $g\equiv 2\ (3)$.
\item $\mathrm{per}(\mathrm{d}_2^{0,1}(h))=4$ when $g\equiv 3\ (4)$.
\item $\mathrm{per}(\mathrm{d}_2^{0,1}(h))=2$ when $g\equiv 1\ (4)$.
\end{enumerate}
\begin{lemma}\label{lem2}
Let $(X,h)$ be a smooth polarized K3 surface defined over an algebraically closed field. Let $F$ be a divisor on $X$ with $F^2=0$ and $h^0(F)=2$, then $F$ is primitive. 
\end{lemma}
\begin{proof}
We argue by contradiction. If $F=mD$ for some $m>1$, then $F$ is effective and $h\cdot D=\frac{1}{m}h\cdot F>0$, hence $-D$ is not effective and $h^0(-D)=0$. By the Riemann-Roch formula we have $h^0(D)\geq2+\frac{1}{2}D^2=2$. Let $s, t$ be linear independent sections of $H^0(X,\mathcal{O}_X(D))$, then $\{s^it^{m-i}\}_{i=0}^m$ are linearly independent sections of $\mathcal{O}_X(mD)$, for otherwise the non-constant rational function $s/t$ satisfy a nonzero polynomial over the ground field. Therefore we have $h^0(mD)\geq m+1$.
Now we arrive at the contradiction $2=h^0(F)=h^0(mD)\geq m+1$.
\end{proof}

\begin{proposition}\label{prop1}In the aforementioned cases, the required polarized K3 surfaces exist.
\end{proposition}
\begin{proof}
Let $K=\mathbb{C}(a,b)$ be the two-variable purely transcendental extension
of $\mathbb{C}$. Then for any integer $n$, the central simple algebra $$(a,b)_n=\langle x,y|x^n=a,y^n=b,xy=e^{2\pi i/n}\ yx\rangle$$ has period $n$ in $\mathrm{Br}(K)$ and its left ideals of reduced dimension $1$ consist an $(n-1)$-dimensional Severi-Brauer variety $V_n/K$ with the same class. Let us denote the ample generator of $\mathrm{Pic}_{V_n/K}(K)\cong\mathbb{Z}$ by $\mathcal{O}(1)$, then we have $\mathrm{d}_2^{0,1}(\mathcal{O}(1))=(a,b)_n\in\mathrm{Br}(K)$.
So $\mathcal{O}(d)$ is represented by a line bundle on $V_n$ if and only if $n|d$. 

In the constructions below, sections of line bundles are taken over the field of definition, while intersection numbers, dimensions of
spaces of sections, ampleness, and primitivity are checked after
base change to an algebraic closure.

\begin{enumerate}
\item For $g=3k+2$, we take $X\subseteq\mathbb{P}^1\times V_3$ to be a general section of $\mathcal{O}(2)\boxtimes \mathcal{O}(3)$. Let $\ell_1=
\pi_1^*\mathcal{O}(1)|_X$ and $\ell_2=\pi_2^*\mathcal{O}(1)|_X$ be the pullback of hyperplane classes, then $\ell_1^2=0,\ell_2^2=2$ and $\ell_1\cdot\ell_2=3$. Now we take $h=k\ell_1+\ell_2$, so that $h^2=6k+2=2g-2$. The class $h$ is primitive because $h\cdot \ell_1=3$ and $h\cdot\ell_2=3k+2$ are coprime. We know that $h=k\ell_1+\ell_2$ is ample as the restriction of the ambient $\mathcal{O}(k)\boxtimes\mathcal{O}(1)$. The period of $\mathrm{d}_2^{0,1}(h)=\mathrm{d}_2^{0,1}(\ell_2)=(a,b)_3$ equals to $3$.
\item For $g=4k+3$, we take $X\subseteq V_2\times V_4$ to be a general intersection of two $(1,2)$-divisors. Here the Brauer obstruction of $\mathcal{O}(1)\boxtimes\mathcal{O}(2)$ equals to $(a,b)_2+2(a,b)_4=4(a,b)_4=0$, therefore $\mathcal{O}(1)\boxtimes\mathcal{O}(2)$ is a well-defined line bundle on $V_2\times V_4$. Let $\ell_1=\pi_1^*\mathcal{O}(1)|_X,\ell_2=\pi_2^*\mathcal{O}(1)|_X$, then we have $\ell_1^2=0,\ell_2^2=4$ and $\ell_1\cdot\ell_2=4$. We take $h=k\ell_1+\ell_2$, so that $h^2=8k+4=2g-2$. Since $h\cdot\ell_1=4$, if $h=mh'$, we have $m|4$. If $m>1$, then $h=2D$ with $D^2=2k+1$, which is impossible as $K3$ surfaces have even intersection lattices. The finiteness of $\pi_2$ shows the ampleness of $\ell_2$, together with base-point freeness of $\ell_1$, we know that $h$ is ample. Finally, the period of $\mathrm{d}_2^{0,1}(h)=(1+2k)(a,b)_4$ is $4$.
\item For $g=4k+1$, we take $X\subseteq V_2\times\mathbb{P}^1\times\mathbb{P}^1$ to be a general section of $\mathcal{O}(2)\boxtimes\mathcal{O}(2)\boxtimes\mathcal{O}(2)$. Let $\ell_1=\pi_1^*\mathcal{O}(1)|_X$ and $\ell_2=\pi_2^*\mathcal{O}(1)|_X$, then $\ell_1^2=\ell_2^2=0$ and $\ell_1\cdot\ell_2=2$. We take $h=\ell_1+2k\ell_2$, then $h^2=8k=2g-2$. Since the projection $\pi_{12}\colon  X\to V_2\times\mathbb{P}^1$ is finite and $\ell_2$ is base-point free, we know that $h=(\ell_1+\ell_2)+(2k-1)\ell_2$ is ample. Since $h\cdot\ell_2=2$, we need to rule out $h=2h'$, which is equivalent to ruling out $\ell_1=2D$. Since $\ell_1^2=0$ and $h^0(\ell_1)=2$, we apply Lemma \ref{lem2}. Finally, the period of $\mathrm{d}_2^{0,1}(h)=\mathrm{d}_2^{0,1}(\ell_1)=(a,b)_2$ is $2$.
\end{enumerate}
The discussion establishes the existence of required polarized K3 surfaces over $\mathbb{C}(a,b)$.
\end{proof}
\subsection{Proof of Theorem \ref{thm1}} In the previous sections, we first showed the upper bound $$\mathrm{per}(\mathrm{d}_2^{0,1}(h_{\textrm{taut}}))\ | \ \mathrm{gcd}(g+1,12),$$ then we showed that the 2-primary and 3-primary part of $\mathrm{gcd}(g+1,12)$ can always be attained by specific polarized K3 surfaces $(X,h)$. Since $\mathrm{per}(\mathrm{d}_2^{0,1}(h))\ |\ \mathrm{per}(\mathrm{d}_2^{0,1}(h_{\textrm{taut}}))$, one takes the least common multiple over these examples to get the reverse divisibility. 

\section{Proof of Theorem \ref{thm2}}
\subsection{The upper bound}
Let $m=\mathrm{gcd}(g+1,12)$. By Theorem \ref{thm1}, the class $m\cdot h_{\mathrm{taut}}$ is represented by a line bundle $L$ on $S_g$, therefore $c_1(L)^2\in\mathrm{CH}_0(S_g)$ provides a cycle class of degree $m^2\cdot (2g-2)$. Note that $c_2(T_{S_g})\in\mathrm{CH}_0(S_g)$ has degree $24$, so the image of $$\mathrm{deg}\colon\mathrm{CH}_0(S_g)\to\mathbb{Z}$$ contains $\mathrm{gcd}(m^2\cdot (2g-2),24)\mathbb{Z}$, which can be simplified to $2\cdot \mathrm{gcd}(g^2-1,12)\cdot \mathbb{Z}$. 
\subsection{The lower bound}
Recall that for a variety $X$ over a field $k$, the index $\mathrm{ind}(X)$ of $X$ is defined to be the greatest common divisor of degrees of closed points on $X$, so $$\mathrm{Im}(\mathrm{deg}\colon\mathrm{CH}_0(S_g)\to\mathbb{Z})=\mathrm{ind}(S_g)\cdot \mathbb{Z}.$$
We show that the index of each specialization divides the generic index in the following sense: 

\begin{lemma}
Let $(X,h)$ be a primitively polarized K3 surface of degree $2g-2$, defined over a field $K/\mathbb{C}$, then $\mathrm{ind}(X)\ |\ \mathrm{ind}(S_g)$.
\end{lemma}
\begin{proof}
Let $B=(\mathcal{F}_g)_K$ and let $p\colon \mathcal{S}\to B$ be the universal family. Let $x\colon\mathrm{Spec}(K)\to B$ be the classifying map associated with $(X,h)$, and let $d=\mathrm{dim}(\mathcal{F}_g)$. Let $Z$ be a closed point of degree $n$ on $S_g$, let $Z_{K(B)}\subseteq \mathcal{S}_{K(B)}$ be its base change and let $\mathcal{Z}\subseteq\mathcal{S}$ be the closure of $Z_{K(B)}$. Since $p$ is proper, we have $p_*[\mathcal{Z}]=n[B]$ in $\mathrm{CH}_d(B)$.

Since $B$ is a smooth Deligne-Mumford stack, so $x$ is a locally complete intersection morphism of virtual codimension $d$, hence the refined Gysin pullback $x^!$ is integrally defined  \cite[Section 3.1]{zbMATH01383859}. In the Cartesian diagram
$$\xymatrix{X\ar[r]\ar[d]_{p_X}&\mathcal{S}\ar[d]^p\\
\mathrm{Spec}(K)\ar[r]^-x&B
}$$
we have $(p_X)_*x^![\mathcal{Z}]=x^!(p_*[\mathcal{Z}])=nx^![B]=n[\mathrm{Spec}(K)]$, therefore $x^![\mathcal{Z}]\in\mathrm{CH}_0(X)$ is a zero-cycle of degree $n$. Taking the greatest common divisor of degrees over all closed points $Z$
on $S_g$ proves the assertion.
\end{proof}
Since one can detect $S_g$ via multiple specializations, to prove the lower bound, it suffices to construct examples $(X,h)$ such that $\mathrm{ind}(X)$ contains same primary part of $2(g^2-1,12)$:
\begin{enumerate}
\item $8\ |\ \mathrm{ind}(X)$ when $2\nmid g$.
\item $2\ |\ \mathrm{ind}(X)$ when $2\mid g$.
\item $3\ |\ \mathrm{ind}(X)$ when $3\nmid g$.
\end{enumerate}

In order to construct varieties with various indices, we introduce the construction of generic cyclic coverings:
\begin{lemma}\label{lem1}
Let $Y$ be a smooth projective integral $k$-variety and $L$ a line bundle on $Y$ such that $L^{\otimes r}$ is base point free. Let $B=\mathrm{H}^0(Y,L^{\otimes r})$ be the affine space, let $p_1,p_2$ be the projections from $Y\times B$ to its factors, let $\mathcal{L}=p_1^*L$ and let $\pi\colon \mathcal{X}\subseteq\mathbb{V}(\mathcal{L})=\mathrm{Spec}(\mathrm{Sym}^\bullet\mathcal{L}^\vee)\to B$ be universal family of the cyclic $r$-coverings ramified over the tautological section. Let $X/k(B)$ be the generic fiber of $\pi$, then $$\mathrm{ind}(X)=r\cdot\mathrm{ind}(Y).$$
\end{lemma}
\begin{proof}
Let $\mathbb{V}(L)$ be the total space of $L$, and let $\pi_1\colon \mathbb{V}(\mathcal{L})\cong \mathbb{V}(L)\times B\to \mathbb{V}(L)$ be the projection. Since $L^{\otimes r}$ is base-point free, we know that $\pi_1|_{\mathcal{X}}\colon\mathcal{X}\to\mathbb{V}(L)$ is an affine bundle, hence $\mathrm{CH}^n(\mathcal{X})$ is generated by $\pi_1|_{\mathcal{X}}^*\mathrm{CH}^n(\mathbb{V}(L))$ for all $n$. Again, since $\mathbb{V}(L)$ is an affine bundle over $Y$, the group $\mathrm{CH}^n(\mathbb{V}(L))$ is generated by $\mathrm{CH}^n(Y)$. Since every cycle class on $X$ extends to $\mathcal{X}$ by taking closure, we know that the composition of pullbacks and restriction $$\rho\colon \xymatrix{ \mathrm{CH}^n(Y)\ar[r]&\mathrm{CH}^n(\mathbb{V}(L))\ar[r]&\mathrm{CH}^n(\mathcal{X})\ar[r]&\mathrm{CH}^n(X)}$$ is surjective. This map can also be obtained by base change followed by pullback $$\rho\colon \xymatrix{\mathrm{CH}^n(Y)\ar[r]&\mathrm{CH}^n(Y_{k(B)})\ar[r]^-{f^*}&\mathrm{CH}^n(X)},$$ where $f\colon X\to Y_{k(B)}$ is the cyclic covering map. Since $f^*$ multiplies the degree by $r$, we have
$\mathrm{ind}(X)\cdot \mathbb{Z}=\mathrm{deg}(\mathrm{CH}_0(X))=\mathrm{deg}(\rho(\mathrm{CH}_0(Y)))=r\cdot \mathrm{deg}(\mathrm{CH}_0(Y))=(r\cdot \mathrm{ind}(Y))\cdot \mathbb{Z}$.
\end{proof}

\begin{proposition}
In the aforementioned cases, the required polarized K3 surfaces exist.
\end{proposition}
\begin{proof}
We work over $K=\mathbb{C}(a,b,c,d)$ and denote the Severi-Brauer variety associated with the cyclic algebra $(a,b)_2,(c,d)_2$ by $V_2',V_2''$. Note that $A=(a,b)_2\otimes(c,d)_2$ is a division algebra of degree $4$ \cite[Example 1.5.7]{zbMATH05047789}, therefore any splitting field of $A$ has degree divisible by $4$ \cite[Theorem 4.5.8]{zbMATH05047789}. Since the residue field $\kappa(x)$ of any closed point $x$ on $V_2'\times V_2''$ splits both $V_2'$ and $V_2''$, we know that $\kappa(x)$ splits $A$, so $4$ divides $[\kappa(x):K]$. On the other hand, for the canonical divisors $\mathrm{deg}(\pi_1^*K_{V_2'}\cdot \pi_2^*K_{V_2''})=4$, hence $\mathrm{ind}(V_2'\times V_2'')=4$.
\begin{enumerate}
\item For $g=2k+1$: Let $Y=V_2'\times V_2''$. Let $L=\mathcal{O}(2)\boxtimes\mathcal{O}(2)$, and let $X$ be generic double covering of $Y$ with respect to $L^{\otimes2}$. By lemma \ref{lem1}, we know that $\mathrm{ind}(X)=2\cdot\mathrm{ind}(Y)=8$.
Let $\ell_1,\ell_2$ be the pullback of hyperplane classes on $V_2',V_2''$ to $X$, then $\ell_1^2=0,\ell_2^2=0$ and $\ell_1\cdot\ell_2=2$. We take the polarization $h=\ell_1+k\ell_2$, then $h^2=4k=2g-2$. The class $h=(\ell_1+\ell_2)+(k-1)\ell_2$ is ample as a sum of an ample divisor and a base-point free divisor. We argue that $h$ is primitive by contradiction.
Since $h\cdot \ell_2=2$, if $h$ is not primitive, then $h=2h'$ and $h'^2=k$. Since K3 surfaces have even intersection lattices, we write $k=2k_0$. Then $\ell_1=h-k\ell_2=2(h'-k_0\ell_2)$ and  $\ell_1$ would not be primitive. Note that $\ell_1^2=0$ and $h^0(\ell_1)=2$, we apply Lemma \ref{lem2}.
\item For $g=2k$: Let $Y=\mathbb{P}(\mathcal{O}_{\mathbb{P}^1}\oplus\mathcal{O}_{\mathbb{P}^1}(1))$ be the Hirzebruch surface, and let 
$L=\mathcal{O}_Y(-K_Y)$ be the anti-canonical bundle. Let $X$ be the generic double covering of $Y$ ramified over $L^{\otimes2}$, then by Lemma \ref{lem1}, we have $\mathrm{ind}(X)=2$. Let $e,f$ be the class of the $(-1)$-curve on $Y$ and let $f$ be the fiber class on $Y$, and let $\ell_1,\ell_2$ be their pullbacks to $X$. Then we have $
\ell_1^2=-2,\ell_2^2=0,\ell_1\cdot\ell_2=2$. We take the polarization $h=\ell_1+k\ell_2$, then $h^2=4k-2=2g-2$. Now since $g>3$, we have $k\geq2$. The class $h=(\ell_1+2\ell_2)+(k-2)\ell_2$ is ample because $\ell_1+2\ell_2$ is the pullback of the ample divisor $e+2f$ on $Y$ and $\ell_2$ is base-point free. 
The class $h$ is primitive since $h\cdot \ell_2=2$, but $h^2=4k-2\not\equiv0\ (4)$.
\item For $g=3k+1$: We take $Y=\mathbb{P}^1\times\mathbb{P}^1$ and let $L=\mathcal{O}(1,1)$, let $X$ be the generic cyclic triple covering ramified over sections in $L^{\otimes3}$, then $\mathrm{ind}(X)=3$ by Lemma \ref{lem1}. Let $\ell_1,\ell_2$ be the pullback of hyperplane classes on $\mathbb{P}^1\times\mathbb{P}^1$ to $X$, then $\ell_1^2=\ell_2^2=0,\ell_1\cdot\ell_2=3$. We take $h=\ell_1+k\ell_2$, then $h^2=6k=2g-2$. The class $h=(\ell_1+\ell_2)+(k-1)\ell_2$ is ample. Since $h\cdot\ell_2=3$, if $h$ is not primitive, then $h=3h'$ and $9h'^2=6k$, so we write $k=3k_0$, thus $\ell_1=3(h'-k_0\ell_2)$ is not primitive. Since $\ell_1^2=0$ and $h^0(\ell_1)=2$, we apply Lemma \ref{lem2} to get a contradiction.
\item For $g=3k+2$: We take the Severi-Brauer surface $V_3$ associated with the cyclic algebra $(a,b)_3$ and a general $(2,3)$-hypersurface in $\mathbb{P}^1\times V_3$. Since any zero-cycle on $X$
pushes forward to a zero cycle on $V_3$ of the same degree, we know that $3=\mathrm{ind}(V_3)\ |\ \mathrm{ind}(X)$. We take class $h=k\ell_1+\ell_2$ as polarization: in the proof of case (1) in Proposition \ref{prop1}, we already calculated $h^2=2g-2$, verified ampleness and primitivity of $h$.
\end{enumerate}

To sum up, for all $g\geq3$, we exhibited polarized K3 surfaces $(X,h)$ such that $\mathrm{ind}(X)$ and $2(g^2-1,12)$ detect $2$-primary and $3$-primary parts, respectively.
\end{proof}
\subsection{Proof of Theorem \ref{thm2}}
In the previous sections, we first showed that $$\mathrm{ind}(S_g)|2\cdot \mathrm{gcd}(g^2-1,12)$$ then we showed that the 2-primary and 3-primary part of $2\cdot\mathrm{gcd}(g^2-1,12)$ appears as $\mathrm{ind}(X)$ for specific polarized K3 surfaces. Since $\mathrm{ind}(X)\ |\ \mathrm{ind}(S_g)$ one takes the least common multiple over these examples to get the reverse divisibility.
\section*{AI Disclosure}
The author used GPT-6.2 Sol to develop proof strategies and draft parts of the proofs. 

\section*{Acknowledgements}
The author thanks ShanghaiTech GenAI platform for providing access to GPT-6.2 Sol. The author thanks Ziyu Zhang and Haitao Zou for discussions on Kulikov models and supersingular K3 surfaces.

\bibliographystyle{alpha}
\bibliography{references}
\end{document}